\newcommand{\PaperAuthor}{Tian Caolin}
\newcommand{\PaperAffiliation}{%
  Institute of Computational Mathematics and Scientific/Engineering Computing,\\
  Academy of Mathematics and Systems Science, Chinese Academy of Sciences\\[2pt]
  School of Mathematical Sciences, University of Chinese Academy of Sciences}
\newcommand{\PaperEmail}{tiancaolin@lsec.cc.ac.cn}
\newcommand{\PaperDate}{December 15, 2026}
\newcommand{\PaperVersion}{v1}
\newcommand{\PaperTitle}{The Topological Entropy of the Unitary Möbius Function}

\documentclass[11pt,a4paper]{article}
\usepackage[margin=27mm,headheight=15pt,headsep=7mm]{geometry}
\usepackage{amsmath,amsthm,etoolbox,needspace}
\usepackage{unicode-math}
\usepackage[english]{babel}
\usepackage{xcolor,fancyhdr}
\definecolor{linkink}{HTML}{1F4960}
\definecolor{quiet}{HTML}{48545C}
\usepackage[unicode,colorlinks=true,linkcolor=linkink,citecolor=linkink,urlcolor=linkink,
  bookmarksnumbered=true,pdftitle={\PaperTitle},pdfauthor={\PaperAuthor},
  pdfsubject={Sign patterns of the unitary Möbius function},
  pdfkeywords={unitary Möbius function, topological entropy, symbolic dynamics}]{hyperref}

\fancypagestyle{opening}{\fancyhead{}}
\newtheorem{thm}{Theorem}[section]
\newtheorem{prop}[thm]{Proposition}
\newtheorem{lemma}[thm]{Lemma}
\newcommand{\Z}{\mathbb{Z}}
\newcommand{\N}{\mathbb{N}}
\newcommand{\E}{\mathbb{E}}
\newcommand{\ind}{\mathbf{1}}
\newcommand{\avq}{\mathop{\mathbb{E}}_{q\in\mathcal P}}
\newcommand{\dd}{\,\mathrm{d}}
\newcommand{\calN}{\mathcal{N}}
\newcommand{\calZ}{\mathcal{Z}}
\newcommand{\htop}{h_{\mathrm{top}}}
\newcommand{\wt}[1]{\frac{1}{W(#1)}}
\AtBeginDocument{%
  \setlength{\abovedisplayskip}{8pt plus 2pt minus 2pt}%
  \setlength{\belowdisplayskip}{8pt plus 2pt minus 2pt}%
  \setlength{\abovedisplayshortskip}{5pt plus 1pt}%
  \setlength{\belowdisplayshortskip}{5pt plus 1pt}}

\begin{document}
\thispagestyle{opening}
\noindent{\small\color{quiet}Preprint \PaperVersion\hfill\PaperDate}\par
\vspace{2pt}\hrule height 0.35pt
\begin{center}
  \vspace{8pt}
  {\Large\bfseries \PaperTitle\par}
  \ifdefempty{\PaperAuthor}{}{\vspace{9pt}{\large\PaperAuthor\par}}
\end{center}
\begin{quotation}
\small\noindent\textbf{Abstract}\quad
Let \(\omega(n)\) denote the number of distinct prime divisors of \(n\).
We prove that the unitary Möbius function \(g(n)=(-1)^{\omega(n)}\) generates a symbolic system
with topological entropy \(\log 2\).
The proof uses the sign changes induced by division at a prime-square multiple
and is independent of Chowla's conjecture.
\end{quotation}

\section{Introduction and main result}\label{sec:intro}
Write \(\N=\{1,2,\ldots\}\). Let \(\mathcal A\) be a finite alphabet and let \(\sigma\) be the left shift.
For \(a\in\mathcal A^{\N}\), write \(X_a=\overline{\{\sigma^m a:m\ge0\}}\) for the closure of its forward orbit.
Let \(P_a(k)\) count the distinct length-\(k\) blocks occurring in \(a\), so that
\[
 P_a(k)=\#\{(a(n),\ldots,a(n+k-1)):n\ge1\}.
\]
The topological entropy of the associated symbolic system is
\[
 \htop(X_a,\sigma)=\lim_{k\to\infty}\frac{\log P_a(k)}{k}.
\]
All logarithms are natural. The limit exists by subadditivity, since \(P_a(k+l)\le P_a(k)P_a(l)\).

\begin{thm}\label{thm:main}
Let \(g(n)=(-1)^{\omega(n)}\). For every \(k\ge1\) and every sign word \(y\in\{-1,1\}^k\),
\begin{equation}\label{eq:density}
 \liminf_{N\to\infty}\frac{1}{N}
 \#\{1\le n\le N:(g(n+j))_{0\le j<k}=y\}>0.
\end{equation}
Consequently \(P_g(k)=2^k\), the forward orbit closure \(X_g\) is the full two-symbol shift, and
\[
 \boxed{\htop(X_g,\sigma)=\log 2.}
\]
\end{thm}

For a prime \(p\), the value \(g(pm)\) is \(-g(m)\) if \(p\nmid m\) and \(g(m)\) if \(p\mid m\).
Thus, for \(p>k\) and \(\mbox{\(p^2\mid n\)}\), dividing \(n,n+p,\ldots,n+(k-1)p\) by \(p\) preserves
the first sign and reverses every subsequent sign. If a word and its global sign reversal
are identified, this operation is equivalent to flipping only the first sign.
The positive lower bound in \eqref{eq:density} may depend on \(y\).

\section{Logarithmic averages and the first-coordinate flip}\label{sec:law}
Let \(x\ge b\), with \(b\to\infty\). Sample an integer \(n\) from \(x/b<n\le x\) with weights proportional to \(1/n\), so that
\[
 \Pr(n=m)=\frac{1}{mL(x,b)}\quad (x/b<m\le x),\qquad
 L(x,b)=\sum_{x/b<m\le x}\frac{1}{m}=\log b+O(1).
\]
Record the profinite phase \(U\) together with the sign sequence \(X\) by setting
\[
 U=n\in\widehat{\Z},\qquad X_j=g(n+j)\quad(j\in\Z).
\]
Here \(\widehat{\Z}\) is the inverse limit of the finite quotients of \(\Z\), so \(U\) records
the compatible residues of the starting point. Assign arbitrary signs when \(n+j\le0\).
Let \(\eta\) be any weak accumulation point of the joint laws of \((U,X)\).
A fixed translation changes the unnormalized weighted sum of a bounded test function by \(O(1)\).
Since \(L(x,b)\to\infty\), the law \(\eta\) is invariant under
\[
 T(U,X)=\bigl(U+1,(X_{j+1})_{j\in\Z}\bigr).
\]
On each ergodic component of \(\eta\), the law of \(U\) is Haar probability measure, because
addition by one acts transitively on each finite quotient.

Write \(A_d=\{d\mid U\}\), and use \(p,q\) for primes throughout. Under the conditional law on \(A_p\),
define \(U'\) and \(X'\) by
\begin{equation}\label{eq:quotient}
 U'=U/p,\qquad X'_j=(-1)^{\ind_{\{p\nmid U'+j\}}}X_{pj}
 \qquad\Longrightarrow\qquad (U',X')\sim\eta .
\end{equation}
Indeed, the change of variables \(n=pm\) gives the displayed sign transformation,
and the factor \(1/p\) cancels when the weights are normalized. For fixed \(p\), the symmetric
difference of the original and rescaled intervals has harmonic weight \(O(1+\log p)\),
so they have the same limit.

Put \(W(P)=\sum_{p\le P}1/p\), and let \(\iota\) flip coordinate \(0\) and fix all other coordinates.

\begin{prop}\label{prop:flip}
If \(D\) depends only on \(X_0,\ldots,X_{k-1}\) and satisfies \(D(-X)=D(X)\), then
\begin{equation}\label{eq:flip}
 \lim_{P\to\infty}\wt{P}\sum_{p\le P}\frac{1}{p}
       \E_\eta[D(X)\mid A_{p^2}]
 =\E_\eta D(\iota X).
\end{equation}
\end{prop}

\begin{proof}[Proof of Theorem~\ref{thm:main} from Proposition~\ref{prop:flip}]
Write \([y]\) for the cylinder on which the first \(k\) signs form \(y\), and set \([y]_\pm=[y]\cup[-y]\).
If \(\eta([y]_\pm)=0\), then \([y]_\pm\) has conditional probability
zero on every \(A_{p^2}\). Taking \(D=\ind_{[y]_\pm}\) in \eqref{eq:flip} gives
\(\eta([\iota y]_\pm)=0\). Since \(\iota\) is an involution, flipping the first sign preserves
whether the word pair has positive measure.

The unique word pair of length one has measure \(1\). Suppose that every word pair of length
\(k-1\) has positive measure. By stationarity, each word \(u\) of length \(k-1\) satisfies
\[
 0<\eta([u]_\pm)=\eta([(+1,u)]_\pm)+\eta([(-1,u)]_\pm).
\]
At least one term on the right is positive. The first-coordinate flip interchanges the two
word pairs, so both terms are positive. This proves by induction that every finite word pair
has positive measure. Both words in the pair \([(y,-y)]_\pm\) contain \(y\), one as a prefix and
the other starting at coordinate \(k\). Hence
\[
 0<\eta([(y,-y)]_\pm)\le\eta([y])+\eta(T^{-k}[y])=2\eta([y]).
\]

If \eqref{eq:density} fails, there is a sequence \(N_i\to\infty\) along which the frequency
\(\epsilon_i\) of \(y\) among the first \(N_i\) starting points tends to zero. Set \(x_i=N_i\) and
\(b_i=\min(\sqrt{N_i},\epsilon_i^{-1/2})\), with \(0^{-1/2}=+\infty\).
Within this window the unnormalized weight of occurrences of \(y\) is at most
\(b_i\epsilon_i\to0\). Any weak accumulation point along these windows would therefore give
\(\eta([y])=0\), contradicting the positivity just proved. In particular, every finite prefix of
every two-symbol sequence occurs in \(g\), so \(X_g=\{-1,1\}^{\N}\) in the product topology.
\end{proof}

\Needspace{8\baselineskip}
\section{Auxiliary prime averages and the divisibility weight}\label{sec:decrement}
In the Walsh expansion of \(D\), the symmetry \(D(-X)=D(X)\) makes all odd-degree
coefficients vanish. The constant term satisfies \eqref{eq:flip}, so fix
\(S\subseteq\{0,\ldots,k-1\}\) with positive even cardinality and put
\[
 H_d=\prod_{j\in S}X_{dj},\qquad
 \delta=\ind_{\{0\in S\}},\qquad
 w_{p,r}=p^r\ind_{A_{p^r}},\qquad m_{p,r}=\int w_{p,r}H_1\dd\eta.
\]
It suffices to prove \eqref{eq:flip} for \(D=H_1\), whose right-hand side is then
\((-1)^\delta\E_\eta H_1\). Write \(\avq\) for the limit of the unweighted averages
over primes \(q\le Q\) as \(Q\to\infty\), where \(\mathcal P\) is the set of primes.

\begin{lemma}\label{lem:inner}
For every fixed prime \(p\) and \(r\in\{1,2\}\),
\begin{equation}\label{eq:inner}
 m_{p,r}=\avq\int w_{p,r}H_q\dd\eta .
\end{equation}
\end{lemma}

\begin{proof}
Set \(V_q=w_{p,r}H_q\). For \(q\ne p\), apply \eqref{eq:quotient} with prime \(q\), conditional on \(A_q\).
If \(q\nmid U'+j\) for every \(j\in S\), all \(|S|\) signs reverse and their product is unchanged.
Given \(p^r\mid U'\), each exceptional event \(\{q\mid U'+j\}\) has probability \(1/q\). Thus
\begin{equation}\label{eq:err}
 \big|\E_\eta(q\ind_{A_q}V_q)-m_{p,r}\big|\le 2|S|/q .
\end{equation}

We remove the divisibility weight by entropy decrement, as in \cite[Section~3]{TT}. Define
\[
 Z_i=(X_i,(U+i)\bmod p^r),\qquad J_q=(-U)\bmod q\in[0,q),\qquad
 I_q=I_\eta(J_q;Z_{[0,kq)}).
\]
Here \(Z_{[0,l)}=(Z_0,\ldots,Z_{l-1})\), \(I\) denotes mutual information, and \(H\) denotes
Shannon entropy. Process the primes \(q\) in increasing order and write \(C=(J_\ell)_{\ell<q,\,\ell\in\mathcal P}\).
A shift permutes the residue classes in each coordinate of \(C\). By stationarity and the chain rule,
\[
 F_C(l):=\frac{H_\eta(Z_{[0,l)}\mid C)}{l}
 =\frac{1}{l}\sum_{i=0}^{l-1}H_\eta(Z_0\mid Z_{[-i,0)},C).
\]
The summands are nonincreasing in \(i\), hence \(F_C(l)\) is nonincreasing in \(l\).
By the Chinese remainder theorem, \(J_q\) and \(C\) are independent. It follows that
\[
 \frac{I_q}{kq}\le\frac{I_\eta(J_q;Z_{[0,kq)}\mid C)}{kq}
 =F_C(kq)-F_{(C,J_q)}(kq).
\]
Since \(kq\) increases with \(q\), the monotonicity of \(F_C\) gives a telescoping bound
\(\sum_q I_q/(kq)\le H_\eta(Z_0)\).

Using \(\{J_q=j\}=T^{-j}A_q\) and stationarity, we obtain
\[
 \E_\eta[V_q\circ T^{J_q}]
 =\sum_{j=0}^{q-1}\E_\eta[\ind_{\{J_q=j\}}V_q\circ T^j]
 =\E_\eta(q\ind_{A_q}V_q).
\]
If \(J_q\) is replaced by a uniformly distributed position independent of the process,
the expectation becomes \(\E_\eta V_q\). In both cases the integrand is determined by the position
and \(Z_{[0,kq)}\), since the largest index used is \((q-1)+(k-1)q=kq-1\).
The relative entropy between the joint law and the product of its marginals is \(I_q\).
Pinsker's inequality and the bound \(|V_q|\le p^r\) give the first estimate below.
The second follows from Cauchy--Schwarz and the divergence of the sum of the reciprocals of the primes.
\[
 \big|\E_\eta[(q\ind_{A_q}-1)V_q]\big|\le p^r\sqrt{2I_q},\qquad
 \wt{Q}\sum_{q\le Q}\frac{\sqrt{I_q}}{q}
 \le\sqrt{\frac{kH_\eta(Z_0)}{W(Q)}}\longrightarrow0 .
\]
Together with \eqref{eq:err}, this shows that the normalized \(1/q\)-weighted average of
\(\int V_q\dd\eta\) converges to \(m_{p,r}\). Its unweighted prime average converges by
\cite[Theorem~4.3]{FH}, and partial summation shows that both limits agree.
\end{proof}

\section{Comparing the two common differences}\label{sec:compare}
\begin{proof}[Proof of Proposition~\ref{prop:flip}]
Fix \(p>k\). Apply \eqref{eq:quotient} on \(A_{p^2}\). Since \(p\mid U'\), we have \(X'_0=X_0\).
For \(q\ne p\) and every nonzero \(j\in S\), we have \(X'_{qj}=-X_{pqj}\).
The resulting factor in the product is \((-1)^{|S|-\delta}=(-1)^\delta\).
The condition \(p\mid U'\) corresponds to \(p^2\mid U\) before the change of variables,
so Lemma~\ref{lem:inner} gives
\begin{equation}\label{eq:compare}
 m_{p,2}=\avq\int w_{p,2}H_q\dd\eta,\qquad
 (-1)^\delta m_{p,1}=\avq\int w_{p,2}H_{pq}\dd\eta .
\end{equation}

Fix an ergodic component \(\xi\) and write \(f=X_0\). In the two prime averages on the right of
\eqref{eq:compare}, keep the factor \(w_{p,2}f^\delta\) at coordinate \(0\). By the characteristic
factor theorem for multiple ergodic averages along the primes \cite[Theorem~4.3]{FH}, we may
replace \(f\) at every positive index by \(f_\infty=\E_\xi(f\mid\calZ_\infty)\), where
\(\calZ_\infty\) is the infinite-step nilfactor. Use the constant function \(1\) at the missing
indices when applying the theorem.

Given \(\varepsilon>0\), choose a function \(b\), measurable with respect to a finite-dimensional
ergodic nilsystem factor \(\calN\), with \(|b|\le1\) and \(\int R\dd\xi<\varepsilon\), where
\(R=|f_\infty-b|\). Such a choice follows from \cite[Appendix~A.4]{FH} and is independent of \(p\).
On \(\calN\) there is an integer \(d\ge1\) such that the ergodic components of \(T^d\) are totally
ergodic. By \cite[Section~4.2.2 and Corollary~5.5]{FH}, when \(p\nmid d\) the two prime averages
of the products over the positive indices have the same \(L^2\) limit after replacing
each \(f_\infty\) by \(b\). Integrating against the fixed factor at coordinate \(0\) preserves
this equality.

For nonzero \(j\in S\) and \(t\in\{1,p\}\), shifting the variable of integration changes
the weight to \(p^2\ind_{\{U\equiv tqj\bmod p^2\}}\).
Fixing \(p\) and applying the prime number theorem in arithmetic progressions to the average over \(q\) gives
\[
 \avq\int w_{p,2}(R\circ T^{tqj})\dd\xi
 =\int R
 \begin{cases}
   \dfrac{p}{p-1}\ind_{\{p\nmid U\}},&t=1,\\[3pt]
   \dfrac{p^2}{p-1}\ind_{\{p\mid U,\ p^2\nmid U\}},&t=p
 \end{cases}
 \dd\xi .
\]
Put \(B_P=\sum_{p\le P}\ind_{A_p}\). Because \(U\) has Haar probability law,
\(\E_\xi B_P=W(P)\) and \(\operatorname{Var}_\xi B_P\le W(P)\), so \(B_P/W(P)\to1\) in \(L^2(\xi)\).
Expand the difference of the products one factor at a time. For each positive index, the total
error from both common differences, after taking the normalized \(1/p\)-weighted average, is at most
\[
 2\int R\dd\xi+2\int R\,\frac{B_P}{W(P)}\dd\xi+o(1).
\]
Thus the limit superior of the normalized \(1/p\)-weighted average of the absolute difference
of the two prime averages is at most \(4|S|\varepsilon\). Let \(\varepsilon\downarrow0\).
On each ergodic component, both prime averages are bounded in absolute value by \(1\).
Integrating over the ergodic decomposition and using bounded convergence and the triangle inequality gives
\[
 \wt{P}\sum_{p\le P}\frac{|m_{p,2}-(-1)^\delta m_{p,1}|}{p}\longrightarrow0 .
\]
We also have \(B_P/W(P)\to1\) in \(L^2(\eta)\).
The normalized \(1/p\)-weighted average of \(m_{p,1}\) is therefore
\(\int H_1 B_P/W(P)\dd\eta\to\E_\eta H_1\). This proves \eqref{eq:flip}.
\end{proof}

If the all-orders Chowla conjecture for ordinary averages holds, the ordinary empirical
measures of the Liouville function \(\lambda\) converge to the fair Bernoulli measure.
Since \(g/\lambda\) can be approximated in natural density by periodic sequences, the
ordinary empirical measures of \(g\) converge to the same measure. Both systems then have
topological entropy \(\log 2\), and the limiting measures have entropy \(\log 2\)
\cite[Propositions~4.9 and~6.7]{EKLR}. Under the same hypothesis, the ordinary empirical
measures of the classical Möbius function \(\mu\) converge to the law obtained by assigning
independent fair signs at the squarefree positions and zeros elsewhere. The topological and
limiting measure-theoretic entropies are \((6/\pi^2)\log 3\) and \((6/\pi^2)\log 2\), respectively
\cite[Lemma~4.6, Corollary~6.6, Section~6.1 and Proposition~A.4]{EKLR}.
For all-order ordinary correlations with periodic weights, see also the preprint
\cite[Theorem~1]{V}. The main theorem and its proof are independent of Chowla's conjecture.
\section*{Use of AI tools}
The main mathematical reasoning in this paper was carried out using GPT-6.3 Astra and GPT-6.2 Astra.

\medskip
\noindent\begin{minipage}{\linewidth}
\small
\ifdefempty{\PaperAffiliation}{}{\PaperAffiliation\par}
\ifdefempty{\PaperEmail}{}{\href{mailto:\PaperEmail}{\texttt{\PaperEmail}}\par}
\end{minipage}
\end{document}